\documentclass[11pt]{article}
\usepackage[T1]{fontenc}
\usepackage{lmodern}
\usepackage[a4paper,margin=25mm]{geometry}
\usepackage{amsmath,amssymb,amsthm,mathtools,microtype}
\usepackage{enumitem}
\usepackage[colorlinks=true,linkcolor=blue,citecolor=blue,urlcolor=blue]{hyperref}
\usepackage{tikz,xcolor}
\usetikzlibrary{arrows.meta}
\definecolor{darkgreen}{RGB}{0,100,0}

\theoremstyle{plain}
\newtheorem{theorem}{Theorem}[section]
\newtheorem{lemma}{Lemma}[section]
\newtheorem{proposition}{Proposition}[section]
\newtheorem{corollary}{Corollary}[section]
\newtheorem{conjecture}{Conjecture}[section]
\newtheorem{claim}{Claim}[section]

\theoremstyle{definition}

\newtheorem{problem}{Problem}[section]

\theoremstyle{remark}

\title{{Spanning arc-disjoint  strong subdigraphs in dense digraphs}}
\author{Jia Zhou\textsuperscript{1}, J{\o}rgen Bang-Jensen\textsuperscript{2,3}, Yunshu Gao\textsuperscript{1}\thanks{Corresponding author: gysh2004@gmail.com}\unskip\\[2mm]
\textsuperscript{1} School of Mathematics and Statistics, Ningxia University,\\ Yinchuan 750021, China\\
\textsuperscript{2} Department of Mathematics and Computer Science, University of\\ Southern Denmark, Odense DK-5230, Denmark\\
\textsuperscript{3} School of Mathematics, Shandong University, Jinan 250100, China}
\date{}

\begin{document}
\maketitle

\begin{abstract}
Kelly conjectured in 1968 that the arc set of every regular tournament decomposes into arc-disjoint hamiltonian cycles. The conjecture, famously known as the Kelly Conjecture, has been verified by K\"uhn and Osthus for sufficiently large regular tournaments but remains open in general. Generalizing the Kelly conjecture, Bang-Jensen and Yeo conjectured that every $k$-arc-strong tournament $T$ contains $k$ pairwise arc-disjoint spanning strong subdigraphs, and proved this under the additional assumption that the minimum semidegree $\delta^0(T)$ satisfies that  $\delta^0(T)\ge37k$. In this paper, we prove the latter conjecture for every fixed $k$ and all sufficiently large $k$-arc-strong tournaments. Indeed, we prove the following more general result. For every choice of fixed integers $k\ge2$ and $\ell\ge0$, every $k$-arc-strong digraph $D$  of sufficiently large order (depending on $k,\ell$) with {minimum degree} $\delta(D)\ge |V(D)|-\ell-1$ admits $k$ pairwise arc-disjoint spanning strong subdigraphs. In particular, this confirms another conjecture of Bang-Jensen and Yeo: for each positive integer $k$,  with only finitely many exceptions, every $k$-arc-strong semicomplete digraph, admits a decomposition into $k$ arc-disjoint spanning strong subdigraphs.  Our proof {uses Ramsey's theorem, Mader's  splitting-off theorem for arc-connectivity} and Schrijver's packing theorem for bibranchings to construct $k$ arc-disjoint spanning strong subdigraphs. 
\end{abstract}


\section{Introduction}

The existence of pairwise arc-disjoint spanning strong subdigraphs constitutes a natural packing problem in digraphs {analogous to packing edge-disjoint spanning trees in undirected graphs}. A \textbf{strong arc decomposition} of $D=(V,A)$ is a partition $A=A_1\dot\cup A_2$ such that both $(V,A_1)$ and $(V,A_2)$ are strong. {The existence of} strong arc decompositions has been characterized for several generalizations of tournaments, including \textbf{semicomplete digraphs}, i.e.,  digraphs with no pair of non-adjacent vertices, \textbf{locally semicomplete digraphs} (the in-neighborhood and the out-neighborhood of every vertex in the digraph both induce semicomplete digraphs), \textbf{semicomplete compositions} (the digraph is the composition of $S$ and $H_1,H_2,\dots,H_t$ having the form $S[H_1,H_2,\dots,H_t]$, where $S$ is a semicomplete digraph and each $H_i$ is an arbitrary digraph), and \textbf{split digraphs} (the vertex set of the digraph admits a partition into an independent set and a set that induces a semicomplete subdigraph). Bang-Jensen and Huang proved that every $2$-arc-strong locally semicomplete digraph admits a strong arc decomposition, except for the square of an even cycle \cite{BJHuang2012}. Bang-Jensen, Gutin, and Yeo characterized the semicomplete compositions that admit a strong arc decomposition \cite{BGY}. Bang-Jensen and Wang established a sufficient condition by showing that every $3$-arc-strong split digraph admits a strong arc decomposition \cite{BJWang2025}. Ai, He, Li, Qin, and Wang obtained a complete characterization for split digraphs with a strong arc decomposition \cite{Ai2024}. The following conjecture {due to Bang-Jensen and Yeo} concerns arbitrary digraphs.
\begin{conjecture}\label{conj1}
\cite{BY} There exists a natural number $K$ such that every $K$-arc-strong digraph contains a strong arc decomposition.
\end{conjecture}

A stronger generalization is to seek a partition $A=A_1\dot\cup A_2\dot\cup \cdots \dot\cup A_k$ {of the arcs of} a {$k$-arc-strong} digraph $D=(V,A)$ such that each $(V,A_i)$ is strong, where $i\in [k]$. This {is the} directed counterpart of the problem of finding $k$ edge-disjoint spanning trees in an undirected graph. Here the  well-known theorems of Nash-Williams \cite{nashwilliams1961edge} and Tutte \cite{tutte1961decomposing}
show that every $2k$-edge-connected graph admits $k$ edge-disjoint spanning trees (see e.g. \cite[Theorem 9.4.2]{BG}), i.e., contains $k$ edge-disjoint spanning connected subgraphs. In this direction, Bang-Jensen and Yeo posed the following conjecture.
  \begin{conjecture} \label{conj2}\cite{BY}
A tournament $T$ can be decomposed into $k$ arc-disjoint spanning strong subdigraphs if and only if $T$ is $k$-arc-strong.
\end{conjecture}

 {When the order of $T$ is $2k+1$,  Conjecture \ref{conj2} becomes the famous Kelly conjecture (mentioned as early as in Exercise 9 in Section 4 of \cite{moon1968}) claiming that the arc set of a $k$-regular tournament can be decomposed into $k$ arc-disjoint hamiltonian cycles}. {The Kelly conjecture is still open for general $k$ but was proved by K\"uhn and Osthus for sufficiently large $k$ \cite{kuhnAM237}}. Bang-Jensen and Yeo proved the following result supporting  Conjecture \ref{conj2}.
\begin{theorem}\label{thm1}\cite{BY}
Every $k$-arc-strong tournament with minimum in- and out-degree at least $37k$ contains $k$ arc-disjoint spanning subdigraphs $H_1,H_2,\dots,H_k$ such that each $H_i$ is strongly connected.
\end{theorem}

{In this paper}   we consider the $k$ arc-disjoint spanning strong subdigraphs packing problem in dense digraphs and prove the following main theorem.

\begin{theorem}\label{thm:general}
For every pair of integers $k\ge2$ and $\ell\ge0$, there exists an integer {$n_0=n_0(k,\ell)$} such that every {$k$-arc-strong} digraph $D$ of order {$n\ge n_0$ satisfying $\delta(D)\ge n-\ell-1$ contains} $k$ pairwise arc-disjoint spanning strong subdigraphs.
\end{theorem}

Taking $\ell=0$ in Theorem \ref{thm:general}, we immediately obtain the following {result}, which removes the minimum
semidegree condition in Theorem~\ref{thm1}
for sufficiently large tournaments and {confirms} Conjecture \ref{conj2} for every fixed $k$ and all sufficiently large $k$-arc-strong tournaments.

\begin{corollary}\label{cor1}
For every integer $k\ge2$, there exists an integer {$n_0=n_0(k)$} such that every $k$-arc-strong {semicomplete digraph} of order {$n\ge n_0$} contains $k$ pairwise arc-disjoint spanning strong subdigraphs.
\end{corollary}

Indeed, Corollary \ref{cor1} also confirms the following conjecture of Bang-Jensen and Yeo on arc-decompositions of $k$-arc-strong semicomplete digraphs.

\begin{conjecture}\label{conj3}\cite[Conjecture 6.4]{BY}
    {Except for finitely many exceptions for each $k$, every $k$-arc-strong semicomplete digraph can be decomposed in $k$ arc-disjoint spanning strong subdigraphs.}
\end{conjecture}

{There is also a consequence for in- and out-branchings with prescribed roots.}
{An \textbf {out-tree} is an oriented tree containing precisely one vertex of in-degree zero, called the root, and all remaining vertices have in-degree one. An \textbf {in-tree} is an oriented tree containing precisely one vertex of out-degree zero, called the root, and all remaining vertices have out-degree one.} Further, an \textbf{out-branching}
is a spanning out-tree, and an \textbf{in-branching} is a spanning in-tree.  
\begin{corollary}\label{cor:prescribed-branchings}
Let $k\ge1$ and $\ell\ge0$ be integers. Let $n_0=n_0(2k,\ell)$
be as in Theorem~\ref{thm:general}. Suppose that $D$ is a $ 2k$-arc-strong digraph of order $n\ge n_0$ with $\delta(D)\ge n-\ell-1$.  For {every choice of}  vertices $u_1,\ldots,u_k,v_1,\ldots,v_k$, not necessarily distinct, {$D$ has} $2k$ pairwise arc-disjoint branchings, $B_{u_1}^+,\ldots{},B_{u_k}^+, B_{v_1}^-, \ldots{}, B_{v_k}^-$ such that $B_{u_i}^+$ is an out-branching rooted at $u_i$ for $i\in [k]$ and $B_{v_j}^-$ is an in-branching rooted at $v_j$ for $j\in [k]$.
\end{corollary}
\begin{proof}
Suppose that $D$ is a $ 2k$-arc-strong digraph of order $n\ge n_0(2k,\ell)$ with $\delta(D)\ge n-\ell-1$. For {every choice of}  vertices $u_1,\ldots,u_k,v_1,\ldots,v_k$, not necessarily distinct, {$D$ has} $2k$ pairwise arc-disjoint  spanning strong subdigraphs by applying Theorem~\ref{thm:general}, with $2k$ in place of $k$. 
From the first $k$ resulting spanning strong subdigraphs choose the
out-branchings with roots $u_i$; from the other $k$ choose the
in-branchings with roots $v_i$. Consequently, {all of the $2k$ branchings} are pairwise arc-disjoint, which completes the proof.
\end{proof}

The rest of the paper is organized as follows. Section~2  presents basic notation, standard definitions, and several preliminary lemmas required throughout the paper. In Section~3, we present a sketch of the proof of Theorem~\ref{thm:general}, prove several technical lemmas and give the complete proof of Theorem~\ref{thm:general}. Section~4 provides further concluding remarks.

\section{{Terminology} and Preliminaries}

{Notation and terminology not defined here are consistent with \cite{BG}.} All digraphs in this paper are finite and have no loops or parallel arcs. A \textbf{directed multigraph} may contain parallel arcs and has no loops, where parallel arcs are distinct and counted with multiplicity.  A digraph may contain a pair of oppositely directed arcs.  {For $v\in V(D)$, let $\boldsymbol{N_D^+(v)}$ and $\boldsymbol{N_D^-(v)}$ denote the \textbf{out-neighbourhood} and \textbf{in-neighbourhood} of $v$, respectively.} Denote  $\boldsymbol{d_D^+(v)}$ and $\boldsymbol{d_D^-(v)}$ by the out-degree and in-degree of $v$, respectively. Let $\boldsymbol{\delta^+(D)}=\min_{v\in V(D)}d_D^+(v)$, $\boldsymbol{\delta^-(D)}=\min_{v\in V(D)}d_D^-(v)$, and $\boldsymbol{\delta^0(D)}=\min\{\delta^+(D),\delta^-(D)\}$. For $S\subseteq V(D)$, define $\boldsymbol{N_D^+(S)}=\bigcup_{v\in S}N_D^+(v)$ and $\boldsymbol{N_D^-(S)}=\bigcup_{v\in S}N_D^-(v)$. Also, let $\boldsymbol{d_D^+(S)}$ and $\boldsymbol{d_D^-(S)}$ denote the numbers of arcs leaving and entering $S$, respectively. For directed multigraphs, degrees and cut
sizes are counted with multiplicity, and parallel arcs
are regarded as distinct arcs. For every non-negative integer $t$, let $\boldsymbol{B_t^+(D)}=\{v\in V(D):d_D^+(v)\le t\}$ and $\boldsymbol{B_t^-(D)}=\{v\in V(D):d_D^-(v)\le t\}$. For disjoint vertex sets $X,Y$, the notation $\boldsymbol{X\to Y}$ means that $xy$ is an arc for every $x\in X$ and $y\in Y$. 

For $X\subseteq V(D)$, let $\boldsymbol{D[X]}$ denote the subdigraph induced by $X$, and let $\boldsymbol{D-X}=D[V(D)\setminus X]$. If $F\subseteq A(D)$, then $D-F$ denotes the digraph obtained by deleting the arcs in $F$; for a single arc $e$, write {$D-e$ instead of $D-\{e\}$}. If $F$ is a set of new arcs on $V(D)$, then $\boldsymbol{D+F}$ denotes the directed multigraph obtained by adding the arcs in $F$, with multiplicities retained.

 For a digraph $D$, let $\boldsymbol{U(D)}$ be its \textbf{underlying graph}, where two distinct vertices are adjacent if and only if at least one of the two possible arcs is present. We write $\boldsymbol{d_D(v)}:=d_{U(D)}(v)$ and define $\boldsymbol{\delta(D)}:=\delta(U(D))$. For an undirected graph {$G$, let $\boldsymbol{\overline G}$} denote its complement.  For a digraph of order $n$, the condition $\boldsymbol{\delta(D)}\ge n-\ell-1$ is equivalent to every vertex having at most $\ell$ non-neighbours. We write $\boldsymbol{\alpha(D)}$ for the independence number of $U(D)$ and use $\boldsymbol{[k]}=\{1,\ldots,k\}$. We write $\boldsymbol{\lambda(D)}=\min\{d_D^+(X):\varnothing\ne X\subsetneq V(D)\}$ {and say that $D$} is \textbf{$k$-arc-strong} if and only if $\lambda(D)\ge k$.

All paths and cycles are directed, and their lengths are {the number of} arcs.  An \textbf{oriented graph} is a digraph with no 2-cycle. A \textbf{complete digraph} has both arcs between every pair of distinct vertices.

The following splitting off operation is crucial for our proof. Let $D$ be a directed multigraph and let $s\in V(D)$
satisfy $d_D^+(s)=d_D^-(s)=r$.
A \textbf{complete splitting off at $s$} consists of
pairing the $r$ arcs entering $s$ with the $r$ arcs
leaving $s$, say
\[
\big((u_1s,sv_1),\ldots,(u_rs,sv_r)\big),
\]
and replacing each pair $(u_is,sv_i)$ by a new arc
$u_iv_i$, for every $i\in[r]$.
The resulting directed multigraph is obtained by
deleting $s$ and all arcs incident with $s$, and
adding the arcs $u_1v_1,\ldots,u_rv_r$.
Any loops created by this operation are discarded.

The following form of Mader's complete splitting theorem will be applied after retaining equal numbers of incoming and outgoing arcs at a vertex {\cite{Mader}; see also  \cite[Corollary~14.1.3]{BG}.}

\begin{theorem}\label{lem:mader}
Let $D$ be a directed multigraph and let $v\in V(D)$ satisfy $d_D^+(v)=d_D^-(v)$. If $d_D^+(X),d_D^-(X)\ge k$ for every nonempty $X\subseteq V(D)\setminus\{v\}$, then there is a complete splitting off at $v$ for which the resulting directed multigraph on $V(D)\setminus\{v\}$ is $k$-arc-strong.
\end{theorem}

The following form of Edmonds' branching theorem supplies the desired branchings in the proof. 

\begin{theorem}\label{lem:edmonds}
\cite{Edmonds} Let $D$ be a directed multigraph and let $r\in V(D)$. Then $D$ contains $k$ pairwise arc-disjoint spanning out-branchings rooted at $r$ if and only if $d_D^-(X)\ge k$ for every nonempty $X\subseteq V(D)\setminus\{r\}$. The corresponding statement for in-branchings follows by reversing all arcs.
\end{theorem}

For a multigraph $H$, let $\Delta(H):=\max\{d_H(v):v\in V(H)\}$
denote its \textbf{maximum degree}. A \textbf{proper edge-colouring} of $H$ is an assignment of colours to its edges such that any two edges sharing a common endpoint receive different colours.
The minimum number of colours required for a proper edge-colouring of $H$ is the \textbf{edge-chromatic number} of $H$ and is denoted by $\chi'(H)$.

We use the following classical theorem of K\H{o}nig.

\begin{theorem}[K\H{o}nig's  theorem]
\label{thm:konig}\cite{bondy2008}
Let $H$ be a bipartite multigraph. Then
$\chi'(H)=\Delta(H)$.
\end{theorem}

To ensure the subdigraphs are pairwise arc-disjoint, we need the following edge-colouring {result due to Gupta (see Exercise 17.1.18 in \cite{bondy2008})}.

\begin{lemma}\label{lem:edgecover}\cite{bondy2008}
Let $G$ be a bipartite multigraph of minimum degree at least $k$. The edge set $E(G)$ can be coloured with $k$ colours so that every vertex is incident with an edge of every colour.
\end{lemma}

To obtain a large transitive tournament or a complete digraph, we {apply} the following theorem to the complement of the underlying graph of the dense digraph in question.
\begin{theorem}\label{carowei}\cite{Rautenbach2012}
   If $G$ is a graph, then $\alpha(G)\geq\sum_{v\in V(G)}\frac{1}{d_G(v)+1}$.
\end{theorem}

For positive integers $s,t$,  the Ramsey number $R(s,t)$ denotes the least integer $N$ such that every red-blue colouring of the edges of $K_N$ contains a red $K_s$ or a blue $K_t$. 
\begin{theorem}\label{ramsey}\cite{ErdosSzekeres1935}
 For positive integers $s,t$, $R(s,t)\leq \binom{s+t-2}{s-1}$.
\end{theorem}

\begin{theorem}\label{lem:transitive}\cite{EM1964}
{For every integer $L\ge1$, every tournament of order at least $2^{L-1}$ contains a transitive subtournament of order $L$.}
\end{theorem}

In our proofs, we {also} utilize the following easy consequence of Menger's Theorem.
\begin{theorem}\label{menger}
\cite{BG} Let $D$ be a $k$-arc-strong digraph. Then for any two distinct vertices $u$ and $v$ of $V(D)$, there exist $k$ arc-disjoint $(u,v)$-paths.
\end{theorem}

Let $V(D)=S\dot\cup T$. An \textbf{$(S,T)$-bibranching} is {a spanning subdigraph containing} a directed path from every vertex of $S$ to some vertex of $T$, and a directed path from some vertex of $S$ to every vertex of $T$. We apply Schrijver's packing theorem for bibranchings, as formulated by Keijsper and Schrijver, to construct pairwise arc-disjoint strong subdigraphs in Lemma~\ref{lem:twins}.

\begin{lemma}\label{lem:bibranching}\cite[Lemma~2]{KS}
Let $D$ be a digraph with $V(D)=S\dot\cup T$. Then $D$ contains $k$ pairwise arc-disjoint $(S,T)$-bibranchings if and only if $d_D^+(X)\ge k$ for every nonempty $X\subseteq S$ and $d_D^-(Y)\ge k$ for every nonempty $Y\subseteq T$.
\end{lemma}
\section{Proof of Theorem \ref{thm:general}}
In this section, the proof of Theorem \ref{thm:general} is given in Subsection \ref{complete}. To facilitate reading, a proof sketch is presented in Subsection \ref{sketch}, and several preliminary lemmas are collected in Subsection \ref{lemmas}.
\subsection{Proof sketch}\label{sketch}
The proof begins by extracting a large clique {$C$} in $U(D)$. Colour the edges of $C$ that correspond to 2-cycles in $D$ by colour 1 and the rest by  colour 2. Theorem \ref{ramsey} and Theorem \ref{lem:transitive} give a large set $Z\subseteq V(C)$ such that $D[Z]$ is either a complete digraph or a transitive subtournament. We then argue by contradiction and choose a $k$-arc-strong induced subdigraph $U$ of minimum order containing {the set $Z$} and having no $k$ pairwise arc-disjoint spanning strong subdigraphs. If $|V(U)\setminus Z|>h$ with $h$ as in \eqref{h}, Lemma~\ref{lem:delete} provides a vertex $v\in V(U)\setminus Z$ satisfying the degree condition of Lemma~\ref{lem:split}. Since $U$ has no $k$ pairwise arc-disjoint spanning strong subdigraphs,  Lemma~\ref{lem:split} implies that $U-v$ is $k$-arc-strong. The minimality of $U$ gives a contradiction again. Hence $|V(U)\setminus Z|\leq h$. We next use Menger's theorem and a {minimal}-path argument to find a {set $W$ of bounded size} containing $V(U)\setminus Z$ and some $4k$ vertices in $Z$ such that $U[W]$ is $k$-arc-strong. Pigeonhole principle gives a set $Z'\subseteq Z\setminus W$ of $2k$ vertices such that there is a partition $W=A\dot\cup B$ of $W$ satisfying $A\to Z'\to B$. Lemma~\ref{lem:twins} then gives $k$ pairwise arc-disjoint strong subdigraphs on $W\cup Z'$, which are extended to all vertices of $U$. This contradicts the assumption that $U$ contains no $k$ pairwise arc-disjoint spanning strong subdigraphs.

\subsection{Auxiliary lemmas}\label{lemmas}

\begin{lemma}\label{lem:delete}
Let $k\ge2$ and $\ell\ge0$ be integers, let $D$ be a $k$-arc-strong digraph with $\delta(D)\ge |V(D)|-\ell-1$, and let $Z\subseteq V(D)$.  If  $|V(D)|>|Z|+2(\ell+3k)(3\ell+6k+1)+8k+2\ell-6,$ then there is a vertex $v\in V(D)\setminus Z$ such that $\delta^0(D-v)\ge k$, $d_D^+(v),d_D^-(v)\ge2k-1$ and
\[
v\notin N_D^+(B_{\ell+3k}^+(D))\cup N_D^-(B_{\ell+3k}^-(D)).
\]
\end{lemma}

\begin{proof}
{We first show that }
\begin{equation}\label{ballsize}
    |B_t^+(D)|,|B_t^-(D)|\le2t+\ell+1, \text{ for every non-negative integer $t$}.
\end{equation}
Let $s=|B_t^+(D)|$. Since $\delta(D)\ge |V(D)|-\ell-1$, we have $|E(\overline{U(D[B_t^+(D)])})|\le\ell s/2$. 
Hence
\[
t s\ge \sum_{v\in B_t^+(D)}d_D^+(v)\ge |A(D[B_t^+(D)])|\ge\binom{s}{2}-\frac{\ell s}{2}.
\]
If $s>0$, this gives $s\le2t+\ell+1$. The assertion for $B_t^-(D)$ follows by reversing all arcs.

{Using (\ref{ballsize})  we obtain}
\begin{equation*}
    |N_D^+(B_t^+(D))\cup N_D^-(B_t^-(D))|\le t(|B_t^+(D)|+|B_t^-(D)|)\le2t(2t+\ell+1).
\end{equation*}
Take $ t:=\ell+3k$. Then $ |N_D^+(B_{\ell+3k}^+(D))\cup N_D^-(B_{\ell+3k}^-(D))|\le 2(\ell+3k)(3\ell+6k+1)$. By (\ref{ballsize}) with $t:=2k-2$, we get that $|B_{2k-2}^+(D)|,|B_{2k-2}^-(D)|\le4k+\ell-3$. {Thus the assumption that} $|V(D)|>|Z|+2(\ell+3k)(3\ell+6k+1)+8k+2\ell-6,$ {implies that} there is a vertex
\[
v\in V(D)\setminus\bigl(Z\cup N_D^+(B_{\ell+3k}^+(D))\cup N_D^-(B_{\ell+3k}^-(D))\cup B_{2k-2}^+(D)\cup B_{2k-2}^-(D)\bigr).
\]
The fact that $v\notin N_D^+(B_{\ell+3k}^+(D))\cup N_D^-(B_{\ell+3k}^-(D))$ implies that, for every $u\in V(D)\setminus\{v\}$ with $d_D^+(u)\le \ell+3k$, we have $uv\notin A(D)$ and hence $d_{D-v}^+(u)=d_D^+(u)$. Also, for every $u\in V(D)\setminus\{v\}$ with $d_D^+(u)>\ell+3k$, we have $d_{D-v}^+(u)\ge \ell+3k$. The same argument for in-degrees gives $\delta^0(D-v)\ge\min\{\delta^0(D),\ell+3k\}\geq k$.
Since $v\notin B_{2k-2}^+(D)\cup B_{2k-2}^-(D)$, we have $d_D^+(v),d_D^-(v)\ge2k-1$, as desired.  
\end{proof}

To prove Lemma \ref{lem:split}, we need the following lemma. 

\begin{lemma}\label{lem:cuts}
Let $k\ge2$ and $\ell\ge0$ be integers, and let $G$ be a digraph with {$\delta^0(G)\ge k$} and $\delta(G)\ge |V(G)|-\ell-1$. The following hold.
\begin{enumerate}
\item[$(i)$]  {If $X\subsetneq V(G)$ is nonempty and $d_{G}^+(X)\le k-1$, then $|X|\ge k+1$.} 
\item[$(ii)$]  If $X,Y\subseteq V(G)$ are disjoint nonempty sets with $d_G^+(X),d_G^+(Y)\le k-1$, then {$|X|,|Y|\le\ell+k$}. 
\end{enumerate}
The corresponding assertions hold for in-cuts.
\end{lemma}

\begin{proof}
Since $\delta(G)\ge |V(G)|-\ell-1$, every vertex of $G$ is non-adjacent to at most $\ell$ vertices. Hence, for any two disjoint nonempty sets $X,Y\subseteq V(G)$, there are at least $|X|(|Y|-\ell)$ arcs between $X$ and $Y$.

\noindent{{Proof of \rm (i):} Let} $s=|X|$. Since $G$ is simple, it has at most $s(s-1)$ arcs within $G[X]$. Thus,
\[
\begin{aligned}
sk&\le \sum_{x\in X} d_G^+(x)=|A(G[X])|+d^+_G(X)\leq s(s-1)+k-1.
\end{aligned}
\]
Consequently, {$(s-1)(s-k)\geq 1$, and hence $s\geq k+1$.} 
This proves  (i).

{\noindent{Proof of \rm (ii):}}
 Assume {without loss of generality} that $|X|\le|Y|$. {By (i), we have $|X|,|Y|\ge k+1$.}  If $|Y|\ge\ell+k+1$, then
\[
\begin{aligned}
2k-2&\ge d_G^+(X)+d_G^+(Y)\ge |X|(|Y|-\ell)\ge(k+1)^2>2k-2,
\end{aligned}
\]
a contradiction. Thus $|Y|\le\ell+k$, and consequently $|X|\le\ell+k$. Reversing all arcs proves the corresponding assertions for in-cuts.
\end{proof}

\begin{lemma}\label{lem:split}
Let $k\ge2$ and $\ell\ge0$ be integers, let $D$ be a $k$-arc-strong {digraph}, and let $v\in V(D)$. Suppose that $\delta^0(D-v)\ge k$, $\delta(D-v)\ge |V(D-v)|-\ell-1$ and $d_D^+(v),d_D^-(v)\ge 2k-1$, and $v\notin N_D^+(B_{\ell+3k}^+(D))\cup N_D^-(B_{\ell+3k}^-(D))$. 
If $D-v$ is not $k$-arc-strong, then $D$ contains $k$ pairwise arc-disjoint spanning strong subdigraphs.
\end{lemma}

\begin{proof}
Let $A_v^-$ be the set of arcs entering $v$ in $D$. Choose an inclusion-minimal set $I\subseteq A_v^-$ such that $D_1=D-(A_v^-\setminus I)$ is $k$-arc-strong. Then $|I|=d_{D_1}^-(v)\ge k$. For each {arc} $av\in I$, the digraph $D_1-av$ is not $k$-arc-strong, so there is a set $X_a\subseteq V(D)\setminus\{v\}$ with $a\in X_a$ and $d_{D_1}^+(X_a)=k$. Choose a maximal set $X_a^*\subseteq V(D)\setminus\{v\}$ containing $X_a$ and satisfying $d_{D_1}^+(X_a^*)=k$. 
For every $av\in I$, the set $X_a^*$ contains $a$, and {$v$ is an out-neighbour of $X^*_a$ in $D_1$.} 
Thus
\[
d_{D-v}^+(X_a^*)\le d_{D_1}^+(X_a^*)-1=k-1.
\] 

Now, we prove the following property.
\begin{equation}\label{disjoint}
   \text{Any two distinct maximal sets $X,Y\subseteq V(D-v)$ with $d_{D_1}^+(X)=d_{D_1}^+(Y)=k$ are disjoint.} 
\end{equation}
 Otherwise, cut submodularity gives
\begin{equation}\label{submod}
    d_{D_1}^+(X\cap Y)+d_{D_1}^+(X\cup Y)\le d_{D_1}^+(X)+d_{D_1}^+(Y)=2k.
\end{equation}
Since $D_1$ is $k$-arc-strong and both $X\cap Y$ and $X\cup Y$ are nonempty proper subsets of $V(D_1)$, both $d_{D_1}^+(X\cap Y)\geq k$ and $d_{D_1}^+(X\cup Y)\geq k$. Combined with inequality \eqref {submod}, this gives \(d_{D_1}^+(X\cup Y)=k\). Hence $X\cup Y$ is a larger set with out-{degree} $k$, {contradicting the  maximality of $X$ and $Y$.} 

Suppose that $X_a^*$ and $X_{a'}^*$ are distinct for some $av,a'v\in I$. Then $X_a^*\cap X_{a'}^*=\emptyset$ by \eqref{disjoint}. By Lemma~\ref{lem:cuts}(ii), applied to $D-v$, we have $|X_a^*|,|X_{a'}^*|\le\ell+k$. Since $a\in X_a^*$ and $D$ is simple,
\[
d_D^+(a)\le |X_a^*|-1+d_{D-v}^+(X_a^*)+1\le\ell+2k-1.
\]
Thus $a\in B_{\ell+2k}^+(D)$ and $v\in N_D^+(B_{\ell+2k}^+(D))$, {contradicting the choice of $v$}. Hence all the sets $X_a^*$, for $av\in I$, are the same. Denote this common set by $X^*$. Then $k\le |I|\le d^+_{D_1}(X^*)=k$, and hence $|I|=k$.


Let $A_v^+$ be the set of arcs leaving $v$ in $D$. The preceding selection argument applies to the reverse of $D_1$, which gives a set $O\subseteq A_v^+$ of size $k$ such that $D_0=D_1-(A_v^+\setminus O)$ is $k$-arc-strong. This can be done since $D_1$ is $k$-arc-strong, $D_1-v$ is the digraph $D-v$, and for every $vu\in A(D_1)$ we have $d^-_{D_1}(u)=d^-_D(u)>\ell+3k$ by the choice of $v$.

Since $D_0$ is $k$-arc-strong, it satisfies the condition in Theorem~\ref{lem:mader}. Also, $d_{D_0}^+(v)=d_{D_0}^-(v)=k$. Theorem~\ref{lem:mader} therefore supplies a complete splitting off at $v$ preserving $k$-arc-connectivity on $V(D)\setminus\{v\}$; denote the resulting directed multigraph by $D^*$. No arc of $D-v$ is removed. Let $G_0=D-v$. Every new arc $ab\in A(D^*)\setminus A(G_0)$ is represented by a path $avb$ in $D$, and thus the paths $avb$ and $a'vb'$ are arc-disjoint for any two new arcs $ab,a'b'\in A(D^*)\setminus A(G_0)$.

Choose an inclusion-minimal set $F$ of added arcs in $A(D^*)\setminus A(G_0)$ such that $D'=G_0+F$ is $k$-arc-strong. Since $G_0$ is not $k$-arc-strong, $F\ne\varnothing$. Fix an arc $e\in F$. By the minimality of $F$,  $D'-e$ is not $k$-arc-strong. Hence there is a partition $V(G_0)=X\dot\cup Y$ such that $e$ is an arc from $X$ to $Y$, $d_{D'}^+(X)=k$, and
\[
d_{G_0}^+(X)=d_{G_0}^-(Y)\le k-1.
\]
Lemma~\ref{lem:cuts} (i) with $G:=G_0$ gives $|X|,|Y|\ge k+1$.  Let $avb$ be the path representing $e$, where $a\in X$ and $b\in Y$. If $|X|\le\ell+2k$, then
\[
d_D^+(a)\le |X|-1+d_{G_0}^+(X)+1\le\ell+3k-1.
\]
This contradicts $v\notin N_D^+(B_{\ell+3k}^+(D))$. Thus $|X|\ge\ell+2k+1$. Similarly, if $|Y|\le\ell+2k$, then
\[
d_D^-(b)\le |Y|-1+d_{G_0}^-(Y)+1\le\ell+3k-1,
\]
{contradicting that} $v\notin N_D^-(B_{\ell+3k}^-(D))$. Hence $|Y|\ge\ell+2k+1$.

Denote the $k$ arcs of $D'$ from $X$ to $Y$ by $a_ib_i$, $i\in[k]$, with multiplicity. For every nonempty $Z\subseteq X$,
\[
d_{D'[X]}^+(Z)+|\{i:a_i\in Z\}|=d_{D'}^+(Z)\ge k.
\]
Then add a new root vertex $z$ and $k$ new arcs \(a_1z,\ldots,a_kz\) to \(D'[X]\), retaining multiplicities, and denote the resulting directed multigraph by \(D^{**}_X\). Theorem~\ref{lem:edmonds} gives $k$ arc-disjoint in-branchings of $D^{**}_X$ rooted at $z$. Each in-branching uses at least one of the $k$ arcs entering $z$ in $D^{**}_X$, and arc-disjointness implies that each of these arcs is used by exactly one in-branching. Deleting $z$ gives $k$ arc-disjoint spanning in-branchings $I_1,\ldots,I_k$ of $D'[X]$, where $I_i$ is rooted at $a_i$. Similarly, for every nonempty $Z\subseteq Y$,
\[
d_{D'[Y]}^-(Z)+|\{i:b_i\in Z\}|=d_{D'}^-(Z)\ge k.
\]
Add a new root vertex $z$ and the $k$ arcs $zb_1,\ldots,zb_k$ to $D'[Y]$. Theorem~\ref{lem:edmonds} gives $k$ arc-disjoint out-branchings rooted at $z$. Deleting $z$ gives $k$ arc-disjoint spanning out-branchings $O_1,\ldots,O_k$ of $D'[Y]$, where $O_i$ is rooted at $b_i$.

Consider the bipartite multigraph $G_{\text{bi}}$ whose parts are $X$ and $Y$ and whose edges correspond to the arcs from $Y$ to $X$ in $G_0$. The condition $\delta(G_0)\ge |V(G_0)|-\ell-1$ gives each vertex of $X$ at least $|Y|-\ell$ neighbours in $Y$ and each vertex of $Y$ at least $|X|-\ell$ neighbours in $X$. At most $k-1$ arcs of $G_0$ go from $X$ to $Y$. Since $|X|,|Y|\ge \ell+2k+1$, every vertex $u\in V(G_{\text{bi}})$ has 
\[
d_{G_{\text{bi}}}(u)\geq \min\{|X|,|Y|\}-\ell-(k-1)\geq k+2.
\]
Lemma~\ref{lem:edgecover} gives pairwise disjoint arc sets $E_1,\ldots,E_k$ such that, for every $i\in[k]$, every $x\in X$ receives an arc of $E_i$ and every $y\in Y$ sends an arc of $E_i$.

For each $i\in[k]$, let $K_i$ be the spanning subdigraph of $D'$ with
\[
A(K_i)=A(I_i)\cup\{a_ib_i\}\cup A(O_i)\cup E_i.
\]
Every vertex of $X$ reaches $a_i$ in $I_i$ and then reaches $b_i$ along $a_ib_i$. Every vertex of $Y$ is reachable from $b_i$ in $O_i$. For each $x\in X$, some vertex $y\in Y$ sends an arc in $E_i$ to $x$, so $b_i$ reaches $x$ through $y$. For each $y\in Y$, an arc in $E_i$ from $y$ to some $x\in X$ gives a path from $y$ to $a_i$ and then to $b_i$. Thus every vertex both reaches and is reachable from $b_i$. Hence $K_i$ is strong and spans $V(G_0)$. The subdigraphs $K_1,\ldots,K_k$ are pairwise arc-disjoint.

For each $K_i$, replace every arc $e'\in A(K_i)\cap F$ by its representing path of length 2 through $v$ in $D$, and denote the resulting subdigraph by $F_i$. Hence every $F_i$ is strong and satisfies $V(D-v)\subseteq V(F_i)$. The subdigraphs $F_1,\ldots,F_k$ are pairwise arc-disjoint. Let $t$ be the number of $F_1,\ldots,F_k$ containing $v$. Since $D-v$ is not $k$-arc-strong, we have $t\ge1$. At most $k$ incoming and at most $k$ outgoing arcs at $v$ are used by the subdigraphs $F_1,\ldots,F_k$. 
If $t<k$, then at least $(2k-1)-k=k-1\ge k-t$ unused incoming arcs and at least $k-t$ unused outgoing arcs are available at $v$. Assign one unused incoming arc and one unused outgoing arc to each subdigraph not containing $v$. This inserts $v$ into each such strong subdigraph. The resulting $k$ subdigraphs are spanning, strong, and pairwise arc-disjoint.
\end{proof}

The following lemma demonstrates how to obtain $k$ pairwise arc-disjoint spanning strong subdigraphs on $W\cup Z'$ from the sets $W$ and $Z'$ that will be constructed in Subsection~\ref{complete}.

\begin{lemma}\label{lem:twins}
Let $W$ be a $k$-arc-strong digraph, where $k\ge2$, and let $V(W)=A\dot\cup B$ with $|A|,|B|\ge2k-1$. Suppose that $2k$ new vertices $Z':=\{p_1,q_1,\ldots,p_k,q_k\}$ are given and $W^*$ is a digraph with $V(W^*)=V(W)\cup Z'$ and $A(W^*)={A(W)\cup}\{p_iq_i:i\in [k]\}\cup \{az:a\in A, z\in Z'\}$ $\cup \{zb:z\in Z',b\in B\}$. Then $W^*$ contains $k$ pairwise arc-disjoint spanning strong subdigraphs.
\end{lemma}
\begin{proof}
Delete from $W$ all arcs directed from $A$ to $B$ to obtain a new digraph $W'$. {Thus, for every nonempty $U'\subseteq B$ and every nonempty $U''\subseteq A$, we have} $d^+_{W'}(U')\geq k$ and $d^-_{W'}(U'')\geq k$, since $W$ is $k$-arc-strong. Lemma~\ref{lem:bibranching} gives $k$ pairwise arc-disjoint $(B,A)$-bibranchings $J_1,\ldots,J_k$ in $W'$.

{For each $i\in[k]$, fix an arc $b_ia_i\in A(J_i)$ with $b_i\in B$ and $a_i\in A$.} 
For each $i$, choose disjoint sets $R_i^p,R_i^q\subseteq A$, each of size $k-1$, such that $a_i\notin R_i^p$. Choose disjoint sets $S_i^p,S_i^q\subseteq B$, each of size $k-1$, such that $b_i\notin S_i^q$. These choices are possible because $|A|,|B|\ge2k-1$.

For each $i\in[k]$, let $D_i$ be the digraph with {$V(D_i)=V(W)\cup\{p_i,q_i\}$} and
\[
A(D_i)= A(J_i)\cup \{p_iq_i\} \cup \{ap_i:a\in A\setminus R_i^p\}\cup
\{aq_i:a\in A\setminus R_i^q\}\cup
\{p_ib:b\in B\setminus S_i^p\}\cup \{q_ib:b\in B\setminus S_i^q\}.
\]
Indeed, the vertices $p_i$ and $q_i$ are mutually reachable in $D_i$. 
This is because  $p_iq_i\in A(D_i)$ and $q_i$ reaches $p_i$ through {the path $q_ib_ia_ip_i$}. 
Since $R_i^p\cap R_i^q=\varnothing$, every vertex of $A$ reaches at least one of $p_i,q_i$, and hence reaches $p_i$. Since $S_i^p\cap S_i^q=\varnothing$, every vertex of $B$ is reachable from at least one of $p_i,q_i$, and hence from $p_i$. {Since $J_i$ is a $(B,A)$-bibranching, every vertex of $B$ reaches some vertex of $A$ in $J_i$, and every vertex of $A$ is reachable from some vertex of $B$ in $J_i$. As every vertex of $A$ reaches $p_i$ and $p_i$ reaches every vertex of $B$ in $D_i$, it follows that every vertex of $B$ reaches $p_i$ and $p_i$ reaches every vertex of $A$.} Thus  $D_i$ is strong. Since $J_1,\ldots,J_k$ are pairwise arc-disjoint and the additional arcs in $D_i$ are incident with $p_i$ or $q_i$, the digraphs $D_1,\ldots,D_k$ are pairwise arc-disjoint.

For each $i\in[k]$, by the construction of $D_1,\ldots,D_k$, none of the arcs in
\[
\{ap_i:a\in R_i^p\}\cup \{aq_i:a\in R_i^q\}\cup \{p_ib:b\in S_i^p\}\cup \{q_ib:b\in S_i^q\}
\]
belongs to any $D_j$ with $j\in[k]$. Since $|R_i^p|=|R_i^q|=|S_i^p|=|S_i^q|=k-1$, for each $D_j$ with $j\in[k]\setminus\{i\}$, we add the vertices $p_i,q_i$ into $V(D_j)$ and exactly one arc from each of the four sets above into $A(D_j)$. More precisely, for each $i\in[k]$, write
\[
\begin{aligned}
R_i^p&=\{a_{ij}^p:j\in[k]\setminus\{i\}\},& R_i^q&=\{a_{ij}^q:j\in[k]\setminus\{i\}\},\\
S_i^p&=\{b_{ij}^p:j\in[k]\setminus\{i\}\},& S_i^q&=\{b_{ij}^q:j\in[k]\setminus\{i\}\}.
\end{aligned}
\]
For each $j\in[k]$, let $D_j^*$ be the spanning subdigraph of $W^*$ with
\[
A(D_j^*)=A(D_j)\cup \bigcup_{i\in[k]\setminus\{j\}} \{a_{ij}^pp_i,a_{ij}^qq_i,p_ib_{ij}^p,q_ib_{ij}^q\}.
\]
By the construction of $D_1^*,\ldots,D_k^*$, we have $A(D_j^*)\cap A(D_h^*)=\varnothing$ for any distinct $j,h\in[k]$. Since $D_j$ is strong, $A\cup B\subseteq V(D_j)$ and $N_{D_j^*}^-(z)\cap A\neq\varnothing$ and $N_{D_j^*}^+(z)\cap B\neq\varnothing$ for every $z\in Z'\setminus\{p_j,q_j\}$, it follows that $D_j^*$ is strong for each $j\in[k]$.
Thus $D_1^*,\ldots,D_k^*$ are $k$ pairwise arc-disjoint spanning strong subdigraphs of $W^*$. This completes the proof.
\end{proof}

\subsection{Proof of Theorem \ref{thm:general}}\label{complete}
\begin{proof}
    {Define
\begin{equation}\label{h}
h= 2(\ell+3k)(3\ell+6k+1)+8k+2\ell-6,
\end{equation}
{and define}
\begin{equation}\label{eq:M}
M=h+4k+2k(k+1)((h+4k)^2-1) \text{ and } L=4k+M+\ell h+2k(M+1)3^h.
\end{equation}}
{Take}
\begin{equation}\label{eq:N}
n_0=(\ell+1)R(L,2^{L-1}).
\end{equation}

Suppose that $D$ is a $k$-arc-strong digraph of order $n\geq n_0$. Since $\delta(D)\ge n-\ell-1$, we have $\Delta(\overline{U(D)})\le\ell$ and hence $\alpha(\overline{U(D)})\ge n/(\ell+1)$ by Theorem \ref{carowei}.  
Thus $U(D)$ has a clique $C$ of order at least $n/(\ell+1)\ge R(L,2^{L-1})$ by \eqref{eq:N} and $n\ge n_0$. Colour each edge $uv$ of $C$ red if $uv,vu\in A(D)$ and blue otherwise. By {Theorem \ref{ramsey}}, $C$ contains either a red clique of order $L$ or a blue clique of order $2^{L-1}$. Then, by Theorem \ref{lem:transitive}, there is a set $Z\subseteq V(C)$ of order $L$ such that $D[Z]$ is a transitive tournament or a complete digraph.

Suppose that $D$ contains no $k$ pairwise arc-disjoint spanning strong subdigraphs. Let $U$ be a $k$-arc-strong induced subdigraph of $D$ of minimum order such that $Z\subseteq V(U)$ and $U$ contains no $k$ pairwise arc-disjoint spanning strong subdigraphs.  Since $D$ satisfies the corresponding conditions, such a subdigraph $U$ exists. Note that $\delta(U)\ge |V(U)|-\ell-1$ and $U[Z]=D[Z]$ is a transitive tournament or a complete digraph.

\begin{claim}\label{U-Z}
$|V(U)|\le |Z|+h$.
\end{claim}
\begin{proof}
Suppose that $|V(U)|>|Z|+h$. Lemma~\ref{lem:delete} and \eqref{h} give a vertex $v\in V(U)\setminus Z$ such that $\delta^0(U-v)\ge k$, $d_U^+(v),d_U^-(v)\ge 2k-1$, and 
\[
v\notin N_U^+(B_{\ell+3k}^+(U))\cup N_U^-(B_{\ell+3k}^-(U)).
\]
If $U-v$ is not $k$-arc-strong, then Lemma~\ref{lem:split} gives $k$ pairwise arc-disjoint spanning strong subdigraphs in $U$, a contradiction. Thus $U-v$ is $k$-arc-strong. Recall that $d_U^+(v),d_U^-(v)\ge2k-1\ge k$. Any $k$ pairwise arc-disjoint spanning strong subdigraphs of $U-v$ could then be extended to $U$ by assigning distinct incoming and outgoing arcs at $v$ to each subdigraph. Hence $U-v$ contains no such collection, contrary to the minimality of $U$. Therefore $|V(U)|\le |Z|+h$.
\end{proof}

 Our aim is to prove that $U$ contains $k$ pairwise arc-disjoint spanning strong subdigraphs, {hence obtaining the desired contradiction.} To prove this, we first find a set $W\subseteq V(U)$ containing $V(U)\setminus Z$ such that $U[W]$ is $k$-arc-strong and $|W|\le M$. We then apply Lemma~\ref{lem:twins} to obtain $k$ pairwise arc-disjoint strong subdigraphs {on $W$ together with $2k$ vertices of $Z\setminus W$} and extend them to spanning strong subdigraphs of $U$. 

{If $U[Z]$ is a transitive tournament, let $\mathcal{O}$ be the unique transitive ordering of $Z$. If $U[Z]$ is a complete digraph, fix an arbitrary ordering $\mathcal{O}$} of $Z$. In either case, let $P$ and $Q$ consist of the first $2k$ and the last $2k$ vertices of $Z$, respectively. Set $Z_0=Z\setminus(P\cup Q)$ and $X'=(V(U)\setminus Z)\cup P\cup Q$. Then $P\to Z_0\to Q$ and $|X'|\le h+4k$ by Claim \ref{U-Z}. Fix a vertex $r\in X'$. To obtain a $k$-arc-strong subdigraph containing $X'$, we first choose a family of $k$ arc-disjoint paths from $r$ to each vertex of $X'\setminus\{r\}$ and a family of $k$ arc-disjoint paths in the opposite direction. {As $U$ is $k$-arc-strong, Menger's theorem (Theorem~\ref{menger}) implies that for} each $x\in X'\setminus\{r\}$ there exist a family $\mathcal{P}_{r,x}$ of $k$ arc-disjoint $(r,x)$-paths and a family $\mathcal{P}_{x,r}$ of $k$ arc-disjoint $(x,r)$-paths in $U$. Choose each family with minimum total length. Let
\[
\mathcal{P}_{X'}=\{\mathcal{P}_{r,x}:x\in X'\setminus\{r\}\}
 \cup\{\mathcal{P}_{x,r}:x\in X'\setminus\{r\}\}
\ \text{ and }\ 
W=X'\cup\bigcup_{\mathcal P\in\mathcal P_{X'}}
                 \bigcup_{R\in\mathcal P}V(R).
\]

\begin{claim}
$|W|\le M$.
\end{claim}
\begin{proof}
Let $\mathcal{P}$ be a family in $\mathcal{P}_{X'}$, let $R\in\mathcal{P}$, and let $v_1,\ldots,v_t$ be the vertices, in order, of a maximal subpath of $R$ all of whose vertices lie in $Z_0$. Suppose that $t\ge k+2$. Since $U[Z]$ is either a transitive tournament or a complete digraph, we have $\{v_1v_j:3\le j\le k+2\}\subseteq A(U)\setminus A(R)$. Since each path in $\mathcal{P}\setminus\{R\}$ contains at most one arc leaving $v_1$, we have
\[
\left|\{v_1v_j:3\le j\le k+2\}\cap\bigcup_{R'\in\mathcal{P}\setminus\{R\}}A(R')\right|\le k-1.
\]
Hence there exists $j\in\{3,\ldots,k+2\}$ such that $v_1v_j\notin\bigcup_{R'\in\mathcal{P}}A(R')$. Replacing the subpath of $R$ from $v_1$ to $v_j$ by the arc $v_1v_j$ yields a family of $k$ arc-disjoint paths with smaller total length than $\mathcal{P}$, a contradiction. Thus $t\le k+1$.

Notice that \(V(R)\setminus X'\subseteq Z_0\) and \(|V(R)\cap X'|\leq |X'|\). Then $R-X'$ consists of at most $|X'|+1$ maximal subpaths, all of whose vertices lie in $Z_0$.  
Since each such maximal subpath contains at most $k+1$ vertices, by \eqref{eq:M}, we obtain
\[
\begin{aligned}
|W|&\le |X'|+2k(|X'|-1)(|X'|+1)(k+1)\le h+4k+2k(k+1)((h+4k)^2-1)=M.
\end{aligned}
\]
This completes the proof {of the claim.}
\end{proof}

\begin{claim}
$U[W]$ is $k$-arc-strong.
\end{claim}
\begin{proof}
Let $\varnothing\ne S\subseteq W\setminus\{r\}$. We distinguish two cases according {to whether} $S\cap X'=\varnothing$ or not. If $S\cap X'\ne\varnothing$, choose a vertex $x\in S\cap X'$. Since $r\notin S$, every path in $\mathcal{P}_{r,x}$ contains an arc entering $S$ and every path in $\mathcal{P}_{x,r}$ contains an arc leaving $S$. By the construction of $W$, we have
\[
d^-_{U[W]}(S)\ge|\mathcal{P}_{r,x}|=k\quad\text{and}\quad d^+_{U[W]}(S)\ge|\mathcal{P}_{x,r}|=k.
\]
If $S\cap X'=\varnothing$, then $S\subseteq Z_0$. Since $P\cup Q\subseteq W\setminus S$ and $P\to Z_0\to Q$, we have
\[
d^-_{U[W]}(S)\ge|P||S|\ge2k\quad\text{and}\quad d^+_{U[W]}(S)\ge|Q||S|\ge2k.
\]
Consequently, $d^-_{U[W]}(S),d^+_{U[W]}(S)\ge k$ for every nonempty $S\subseteq W\setminus\{r\}$. {Clearly this also implies that we have $d^-_{U[W]}(S'),d^+_{U[W]}(S')\ge k$ for every nonempty proper subset of $W$ which contains $r$.} Thus $U[W]$ is $k$-arc-strong.
\end{proof}

\begin{claim}
There exists $Z'\subseteq Z_0\setminus W$ of size $2k$ and a partition $W=A\dot\cup B$ such that $|A|,|B|\ge2k$ and $A\to Z'\to B$.
\end{claim}
\begin{proof}
{Let $Z_1$ be the set of vertices of $Z_0\setminus W$ which are adjacent to every vertex of $V(U)\setminus Z$, i.e.,} $Z_1=\{z\in Z_0\setminus W:V(U)\setminus Z \subseteq N_U^+(z)\cup N_U^-(z)\}$.
Since $\delta(U)\ge |V(U)|-\ell-1$, every vertex of $V(U)\setminus Z$ is non-adjacent to at most $\ell$ vertices of $U$. Hence $|(Z_0\setminus W)\setminus Z_1|\le\ell|V(U)\setminus Z|\le\ell h$. It follows that
\[
\begin{aligned}
|Z_1|&\ge|Z_0\setminus W|-\ell h\ge|Z|-4k-M-\ell h\ge2k(M+1)3^h.
\end{aligned}
\]

To obtain the desired partition $W=A\dot\cup B$ together with $Z'\subseteq Z_0\setminus W$ satisfying $A\to Z'\to B$, we require all vertices of $Z'$ to lie within a single maximal consecutive segment of $Z_0\setminus W$. In fact, $Z_0\setminus W$ consists of at most $|W\cap Z_0|+1\le M+1$ maximal consecutive segments in the ordering $\mathcal{O}$.  
Partition $Z_1$ into classes such that two vertices $z,z'\in Z_1$ belong to the same class if and only if they lie in the same maximal consecutive segment and 
\[
N_U^-(z)\cap (V(U)\setminus Z)=N_U^-(z')\cap (V(U)\setminus Z)\ \text{and}\  N_U^+(z)\cap (V(U)\setminus Z)=N_U^+(z')\cap (V(U)\setminus Z).
\]
 {Since every vertex of $Z_1$ is adjacent to every vertex of $V(U)\setminus Z$}, for each $x\in V(U)\setminus Z$ and $z\in Z_1$, we have $A(U)\cap\{xz,zx\}\in\bigl\{\{xz\},\{zx\},\{xz,zx\}\bigr\}.$ Thus the number of classes is at most $(|W\cap Z_0|+1)3^{|V(U)\setminus Z|}\le(M+1)3^h$. Since $|Z_1|\ge2k(M+1)3^h$, there exists a class containing at least $2k$ vertices. Choose a set $Z'$ of $2k$ vertices in this class.

We now partition $W$ into two sets $A$ and $B$ such that $A\to Z'\to B$, in order to apply Lemma~\ref{lem:twins}. Let $A_0$ and $B_0$ consist of the vertices of $W\cap Z_0$ preceding and following the maximal consecutive segment containing $Z'$, respectively {in the ordering $\mathcal{O}$}. Since all vertices of $Z'$ lie in the same maximal consecutive segment, we have $W\cap Z_0=A_0\dot\cup B_0$. By the choice of the ordering of $Z$, we have $A_0\to Z'\to B_0$. Define
\[
X_A=\{x\in V(U)\setminus Z:Z'\subseteq N_U^+(x)\}
\quad\text{and}\quad X_B=V(U)\setminus(Z\cup X_A).
\]
Since all vertices of $Z'$ have the same in-neighbourhood and out-neighbourhood in $V(U)\setminus Z$, for every $x\in X_B$ we have $N_U^+(x)\cap Z'=\varnothing$. Since $Z'\subseteq Z_1$, it follows that $Z'\subseteq N_U^-(x)$ for every $x\in X_B$. Hence $X_A\to Z'\to X_B$. Define $A=P\cup A_0\cup X_A$ and $B=Q\cup B_0\cup X_B.$
By the choice of $P,Q,A_0,B_0,X_A,X_B$, we have
\[
W=A\dot\cup B,\qquad |A|,|B|\ge2k,\qquad A\to Z'\to B,
\]
as desired.
\end{proof}

Let $Z'=\{p_1,q_1,\ldots,p_k,q_k\}$, where $p_1,q_1,\ldots,p_k,q_k$ occur in this order in the ordering $\mathcal{O}$ of $Z$. Then $\{p_iq_i:i\in[k]\}\subseteq A(U)$. Since $U[W]$ is $k$-arc-strong, Lemma~\ref{lem:twins} gives $k$ pairwise arc-disjoint spanning strong subdigraphs $H_1,\ldots,H_k$ of $U[W\cup Z']$, i.e.,  $V(H_i)=W\cup Z'$ for every $i\in[k].$

Finally, we extend each $H_i$ to a spanning strong subdigraph of $U$ by adding an incoming arc and an outgoing arc for each vertex of $V(U)\setminus V(H_i)$. Choose distinct vertices $p_1',\ldots,p_k'\in P$ and distinct vertices $q_1',\ldots,q_k'\in Q$. Since $V(U)\setminus(W\cup Z')=Z_0\setminus(W\cup Z')$ and $P\to Z_0\to Q$, for each $i\in[k]$ we have
\[
\{p_i'z:z\in V(U)\setminus(W\cup Z')\}\cup\{zq_i':z\in V(U)\setminus(W\cup Z')\}\subseteq A(U)\setminus\bigcup_{j\in[k]}A(H_j).
\]
For each $i\in[k]$, let $H_i^*$ be the spanning subdigraph of $U$ with
\[
\begin{aligned}
A(H_i^*)=A(H_i)&\cup\{p_i'z:z\in V(U)\setminus(W\cup Z')\}\cup\{zq_i':z\in V(U)\setminus(W\cup Z')\}.
\end{aligned}
\]
Since $H_1,\ldots,H_k$ are pairwise arc-disjoint and $p_i'\ne p_j'$ and $q_i'\ne q_j'$ for any distinct $i,j\in[k]$, the added arcs preserve pairwise arc-disjointness. Since $H_i$ is strong and $p_i'\in N_{H_i^*}^-(z)$ and $q_i'\in N_{H_i^*}^+(z)$ for every $z\in V(U)\setminus V(H_i)$, it follows that $H_i^*$ is strong for each $i\in[k]$. Thus $H_1^*,\ldots,H_k^*$ are $k$ pairwise arc-disjoint spanning strong subdigraphs of $U$, {contradicting the choice of $U$}. Therefore $D$ contains $k$ pairwise arc-disjoint spanning strong subdigraphs. 
This completes the proof of Theorem \ref{thm:general}.
\end{proof}

\section{Concluding remarks}
The proof of Theorem~\ref{thm:general} yields a doubly exponential upper bound on $n_0(k,\ell)$. It would be interesting to determine whether $n_0(k,\ell)$ can be bounded by a polynomial in $k$ and $\ell$.

The following proposition shows that for general digraphs, the condition of being $k$-arc-strong alone is not sufficient when the non-neighbour parameter $\ell$ is unbounded. The construction for \(k=2\) is based on the example of Bang-Jensen, Bessy, and Yeo \cite[Proposition~12]{BBY2022}.

\begin{proposition}\label{obst}
For all integers $k\ge2$ and $m\ge k+1$, there is a digraph $D_{k,m}$
of order $4m$ such that
\[
 \lambda(D_{k,m})=k,\qquad {\delta^0(D_{k,m})=m-1},\qquad
 \delta(D_{k,m})=2m-1=4m-2m-1,
\]
and $D_{k,m}$ has no $k$ arc-disjoint spanning strong subdigraphs.
For every integer $r\ge k$, there is also a $k$-arc-strong oriented graph $G$ of order $4(2r+1)$ with $\delta^0(G)\geq r$ and
$\delta(G)\geq 4r+1$ such that $G$ has no $k$ arc-disjoint spanning strong subdigraphs.
\end{proposition}
\begin{proof}[Proof of Proposition~\ref{obst}]
For each $i\in [4]$, let $V_i=\{v_{i,1},\dots,v_{i,m}\}$. Then $V_1,V_2,V_3,V_4$ are pairwise disjoint. {Add both arcs between every pair of distinct vertices in each $V_i$ {(so each $V_i$ induces a complete digraph)}}. Add {one arc from every vertex of $V_2$ to every vertex of $V_1$ and from every vertex of $V_4$ to every vertex of $V_3$}.
Add the arcs $v_{1,1}v_{2,1}$ and $v_{3,1}v_{4,1}$.
Finally, for each
$(i,j)\in\{(1,3),(3,2),(2,4),(4,1)\}$,
add $v_{i,1}v_{j,h}$ for $1\le h\le k-1$.
Let $D_{k,m}$ denote {the resulting digraph; see Fig. \ref{fig:obstruction-quotient}.}
All specified arcs are distinct, so $D_{k,m}$ is simple. 

\begin{figure}[htbp]
\centering
\begin{tikzpicture}[
 part/.style={
    draw,
    rounded corners,
    minimum width=1.8cm,
    minimum height=.9cm,
    align=center
 },
 arr/.style={-{Stealth[length=2mm]},thick},
 every node/.style={font=\small}
]

\node[part] (V1) at (0,3) {$V_1$};
\node[part] (V2) at (0,0) {$V_2$};
\node[part] (V3) at (6,3) {$V_3$};
\node[part] (V4) at (6,0) {$V_4$};

\draw[arr] (V1) -- node[above] {$k-1$} (V3);
\draw[arr] (V3) -- node[pos=.45,above,sloped,xshift=5mm,yshift=0mm] {$k-1$} (V2);
\draw[arr] (V2) -- node[below] {$k-1$} (V4);
\draw[arr] (V4) -- node[pos=.45,below,sloped,xshift=5mm,yshift=0mm] {$k-1$} (V1);

\draw[arr] (V1) to[bend left=15] node[right] {$1$} (V2);
\draw[arr] (V2) to[bend left=25] node[left] {$m^2$} (V1);

\draw[arr] (V3) to[bend left=15] node[right] {$1$} (V4);
\draw[arr] (V4) to[bend left=25] node[left] {$m^2$} (V3);

\end{tikzpicture}
\caption{The construction of $D_{k,m}$.
Each part $V_i$ induces a complete digraph on $m$ vertices.
There are $k-1$ arcs from $V_1$ to $V_3$, from $V_3$ to $V_2$, from $V_2$ to $V_4$, and from $V_4$ to $V_1$.
There is exactly one arc from $V_1$ to $V_2$ and exactly one arc from $V_3$ to $V_4$.
Moreover, all possible arcs from $V_2$ to $V_1$ and from $V_4$ to $V_3$ are present.}
\label{fig:obstruction-quotient}
\end{figure}
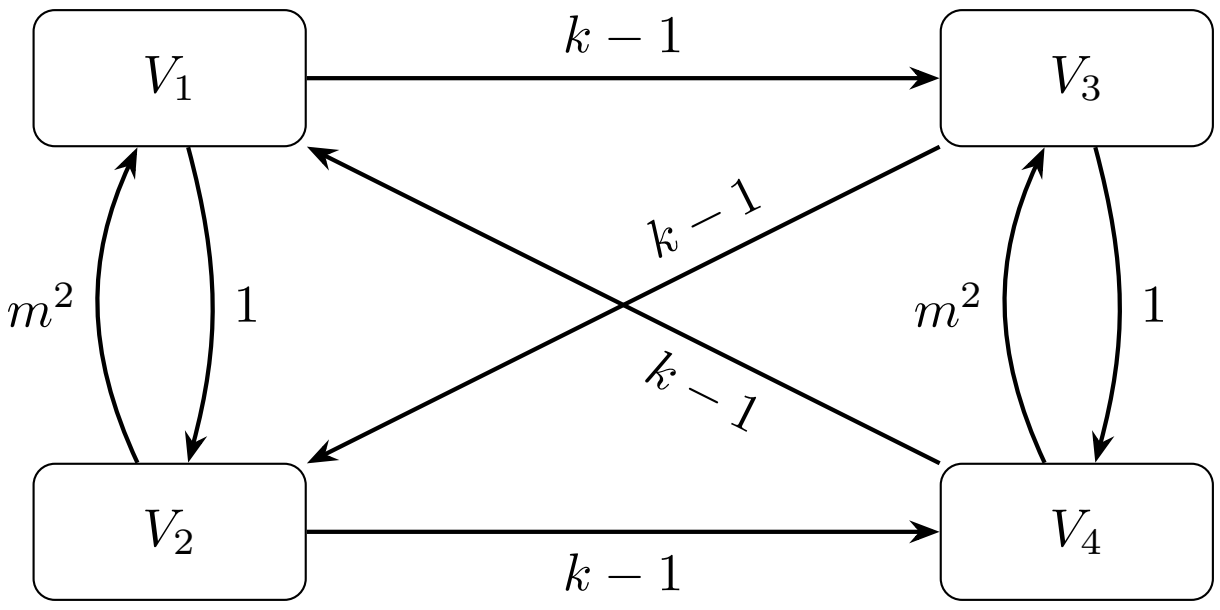

The underlying graph is complete on each of $V_1\cup V_2$ and $V_3\cup V_4$. The construction implies that $\delta(U(D_{k,m}))=2m-1$ and $\delta^0(D_{k,m})=m-1$ ($v_{1,m}$ has out-degree exactly $m-1$).

To verify $\lambda(D_{k,m})=k$, consider a nonempty proper set $X\subset V(D_{k,m})$. If $1\le |X\cap V_i|\le m-1$ for some $i\in [4]$, let $a=|X\cap V_i|$. Then at least $a(m-a)\ge m-1\ge k$ arcs from $X$ to $V(D_{k,m})\setminus X$ have both ends in $V_i$. Otherwise, $X$ is the union of some $V_j$ with $j\in [4]$. It is easy to verify that for any nonempty proper subset $X$ of $V(D_{k,m})$ which is a union of some $V_j$ with $j\in [4]$, there are at least $k$ arcs from $X$ to $V(D_{k,m})\setminus X$. Thus every nontrivial {set has out-degree at least $k$.} Exactly $k$ arcs leave $V_1$, so $\lambda(D_{k,m})=k$.

Suppose that $H_1,\ldots,H_k$ are pairwise arc-disjoint spanning strong subdigraphs of $D_{k,m}$. Since
\[
 d_{D_{k,m}}^+(V_1)=d_{D_{k,m}}^-(V_2)=d_{D_{k,m}}^+(V_3)=d_{D_{k,m}}^-(V_4)=k,
\]
each $H_j$ contains exactly one arc leaving $V_1$, exactly one arc entering $V_2$, exactly one arc leaving $V_3$ and exactly one arc entering $V_4$. For each $j\in[k]$, let $a_j,b_j,c_j,d_j,e_j$ denote the numbers of arcs of $H_j$ from $V_1$ to $V_2$, from $V_1$ to $V_3$, from $V_3$ to $V_2$, from $V_3$ to $V_4$, and from $V_2$ to $V_4$, respectively. Then
\[
 a_j+b_j=1,\qquad a_j+c_j=1,\qquad c_j+d_j=1,\qquad d_j+e_j=1.
\]
It follows that $b_j=c_j=e_j\in\{0,1\}$. Since $H_j$ is strong and the only arcs leaving $V_1\cup V_2$ go from $V_1$ to $V_3$ or from $V_2$ to $V_4$, we have $b_j+e_j\ge1$. Hence $b_j=1$ for every $j\in[k]$. Thus the $k$ pairwise arc-disjoint subdigraphs use $k$ distinct arcs from $V_1$ to $V_3$, although there are only $k-1$ such arcs, a contradiction.

For the oriented version, let $m=2r+1$ with $r\ge k$. We obtain an oriented graph $G$ from $D_{k,m}$ by replacing each complete digraph induced by $V_i$ with the regular tournament on $\mathbb Z_m$ in which $a\to b$ whenever $b-a\pmod m\in\{1,\ldots,r\}$, and deleting the arcs $v_{2,1}v_{1,1}$ and $v_{4,1}v_{3,1}$. By construction, $G$ contains no $2$-cycles and $U(G)=U(D_{k,m})$. Thus $\delta(G)=2m-1=4r+1$. Since $G[V_i]$ is a regular tournament for each $i\in[4]$, we have $\delta^0(G)\ge r$. By construction, no arc from $v_{1,m}$ to $V(G)\setminus V_1$ exists. Hence $d_G^+(v_{1,m})=r$ and $\delta^0(G)=r$.

We next show that $\lambda(G)=k$. For each $i\in[4]$, the tournament $G[V_i]$ is $r$-arc-strong. Indeed, for every nonempty proper subset $S\subsetneq V_i$, regularity gives
\[
d_{G[V_i]}^+(S)=d_{G[V_i]}^-(S)=d_{G[V_i]}^+(V_i\setminus S).
\]
By replacing $S$ with $V_i\setminus S$ if necessary, we may assume that $|S|=a\le r$. Then
\[
d_{G[V_i]}^+(S)=ar-\binom{a}{2}=r+\frac{(a-1)(2r-a)}{2}\ge r.
\]
Let $X$ be a nonempty proper subset of $V(G)$. If $1\le |X\cap V_i|\le m-1$ for some $i\in[4]$, then
\[
d_G^+(X)\ge d_{G[V_i]}^+(X\cap V_i)\ge r\ge k.
\]
Hence we may assume that $X=\bigcup_{i\in I}V_i$ for some nonempty proper subset $I\subsetneq[4]$. Since $1,3,2,4,1$ is a directed cycle in the digraph obtained from $G$ by contracting each $V_i$ into a single vertex $i$, at least $k-1$ arcs leave $X$. If $X$ contains exactly one of $V_1$ and $V_2$, or exactly one of $V_3$ and $V_4$, then at least one additional arc leaves $X$. Thus $d_G^+(X)\ge k$. Otherwise, either $X=V_1\cup V_2$ or $X=V_3\cup V_4$. In both cases,
\[
d_G^+(X)=2(k-1)\ge k.
\]
Since $d_G^+(V_1)=k$, we have $\lambda(G)=k$.

It remains to show that $G$ has no $k$ pairwise arc-disjoint spanning strong subdigraphs. Suppose to the contrary that $H_1,\ldots,H_k$ are such subdigraphs. By construction,
\[
d_G^+(V_1)=d_G^-(V_2)=d_G^+(V_3)=d_G^-(V_4)=k.
\]
Since $H_j$ is a spanning strong subdigraph of $G$ for each $j\in[k]$, and $H_1,\ldots,H_k$ are pairwise arc-disjoint, we have
\[
d_{H_j}^+(V_1)=d_{H_j}^-(V_2)=d_{H_j}^+(V_3)=d_{H_j}^-(V_4)=1
\]
for every $j\in[k]$. Since there are only $k-1$ arcs from $V_1$ to $V_3$, some $H_j$ contains no arc from $V_1$ to $V_3$. As $d_{H_j}^+(V_1)=1$, $H_j$ contains the arc $v_{1,1}v_{2,1}$. Since $d_{H_j}^-(V_2)=1$, no arc from $V_3$ to $V_2$ belongs to $H_j$. As $d_{H_j}^+(V_3)=1$, $H_j$ contains the arc $v_{3,1}v_{4,1}$. Since $d_{H_j}^-(V_4)=1$, no arc from $V_2$ to $V_4$ belongs to $H_j$. Consequently, $d_{H_j}^+(V_1\cup V_2)=0,$ contrary to the strong connectivity of $H_j$. This proves the oriented assertion.
\end{proof}

{The examples in Proposition~\ref{obst} have independence number two and co-bipartite underlying graphs: $V_1\cup V_2$ and $V_3\cup V_4$ each induce a clique in the underlying graph. Thus, for every fixed $k\ge2$, there are infinitely many $k$-arc-strong digraphs, including oriented graphs, with these properties and arbitrarily large minimum semidegree that have no decomposition into $k$ spanning strong subdigraphs.}

\begin{problem}
For fixed $k\ge2$ and $\ell\ge0$, determine the smallest nonnegative integer $d(k,\ell)$ such that every $k$-arc-strong digraph $D$ with $\delta(D)\ge |V(D)|-\ell-1$ and $\delta^0(D)\ge d(k,\ell)$ contains $k$ pairwise arc-disjoint spanning strong subdigraphs.
\end{problem}

The union of $k$ pairwise arc-disjoint spanning strong subdigraphs is $k$-arc-strong. A closely related problem is to determine a spanning $k$-arc-strong subdigraph with the minimum number of arcs. Several related results can be found in \cite{Dalmazzo1977, Edmonds,YGLZ,BJHY,BT,Kang}. Indeed, we can also prove the following theorem, please see {the} Appendix.

\begin{theorem}\label{thm:sparse}
Let $k\ge2$ and $\ell\ge0$ be integers, and let $D$ be a digraph of order $n$ with $\delta(D)\ge n-\ell-1$. If $D$ contains $k$ pairwise arc-disjoint spanning strong subdigraphs, then it contains such subdigraphs $H_1,\ldots,H_k$ satisfying
\[
|A(H_i)|\le n+8k+2\ell-10, \text{ for each }i\in[k].
\]
\end{theorem}

Combining Theorems~\ref{thm:general} and~\ref{thm:sparse}, we may choose the $k$ pairwise arc-disjoint spanning strong subdigraphs in Theorem~\ref{thm:general} so that each has at most $n+8k+2\ell-10$ arcs.

\begin{problem}
For fixed $k\ge2$ and $\ell\ge0$, determine the smallest nonnegative integer $f(k,\ell)$ such that every $k$-arc-strong digraph $D$ of order $n$ with $\delta(D)\ge |V(D)|-\ell-1$ and {$\delta^0(D)\ge d(k,\ell)$} contains $k$ pairwise arc-disjoint spanning strong subdigraphs, each with at most $n+f(k,\ell)$ arcs.
\end{problem}

\section*{Declaration of AI Assistance}
Generative AI tools were used to assist in refining mathematical arguments, identifying potential gaps in proofs, and polishing the language during the preparation of this manuscript. The authors have independently reviewed all revisions and take full responsibility for the contents of the manuscript.

\section*{Appendix}

To prove Theorem \ref{thm:sparse}, we need the following theorem of Bessy and Thomass\'e.
\begin{theorem}\cite{BT}\label{bessy}
    Every strong digraph $D$ of order $n$ has a spanning strong subdigraph with at most $n+2\alpha(D)-2$ arcs.
\end{theorem}

\begin{proof}[Proof of Theorem \ref{thm:sparse}]
Among all collections $H_1,\ldots,H_k$ of $k$ pairwise arc-disjoint spanning strong subdigraphs of $D$, choose one minimizing $\sum_{j=1}^k|A(H_j)|$. For each $j\in[k]$, choose a spanning out-branching $O_j$ and a spanning in-branching $I_j$ with the same root in $H_j$ by Theorem~\ref{lem:edmonds}. The union $O_j\cup I_j$ is strong and spanning. Thus minimality implies that $H_j=O_j\cup I_j$. For every nonempty $S\subseteq V(D)$, the underlying graph
of the subdigraph induced by $S$ in either branching is a forest. Hence each branching contains at most $|S|-1$ arcs with both ends in $S$. Consequently,
\begin{equation}\label{eq:branching-forest}
|A(H_j[S])|\le2(|S|-1)\quad\text{for every nonempty $S\subseteq V(D)$}.
\end{equation}

Fix $i\in[k]$ and let $D_i=D-\bigcup_{j\ne i}A(H_j)$. Since $H_i\subseteq D_i$, the digraph $D_i$ is strong. Let $S$ be a maximum independent set in $D_i$, and write $s=|S|$. Every arc of $D[S]$ belongs to one of the other $k-1$ subdigraphs. Thus {\eqref{eq:branching-forest} gives}
\[
|A(D[S])|\le\sum_{j\ne i}|A(H_j[S])|\le2(k-1)(s-1).
\]
On the other hand, $\delta(D)\ge n-\ell-1$ gives $|E(\overline{U(D[S])})|\le\ell s/2$.  Therefore
\[
|A(D[S])|\ge\binom{s}{2}-\frac{\ell s}{2}=\frac{s(s-\ell-1)}2.
\]
If $s\ge4(k-1)+\ell+1$, then $|A(D[S])|\ge2(k-1)s>2(k-1)(s-1)$, a contradiction. Hence $\alpha(D_i)\le4(k-1)+\ell$.

Applying Theorem~\ref{bessy} to $D_i$ gives a spanning strong subdigraph $F_i\subseteq D_i$ with
\[
|A(F_i)|\le n+2\alpha(D_i)-2\le n+8k+2\ell-10.
\]
By the definition of $D_i$, $F_i$ is arc-disjoint from every $H_j$ with $j\ne i$. Replacing $H_i$ by $F_i$ gives another collection of $k$ pairwise arc-disjoint spanning strong subdigraphs. The minimality of the original collection implies $|A(H_i)|\le|A(F_i)|$. This holds for every $i\in[k]$, proving the theorem.
\end{proof}

\end{document}